\documentclass[11pt]{amsart}

\usepackage{amsmath,amssymb,mathtools}
\usepackage[colorlinks=true,linkcolor=blue,citecolor=blue,urlcolor=blue]{hyperref}
\usepackage{orcidlink}\newtheorem{theorem}{Theorem}[section]
\newtheorem{proposition}[theorem]{Proposition}
\newtheorem{lemma}[theorem]{Lemma}

\theoremstyle{definition}
\newtheorem{question}[theorem]{Question}
\theoremstyle{remark}

\newcommand{\IBrthree}{\operatorname{IBr}_3}
\newcommand{\Irr}{\operatorname{Irr}}
\newcommand{\Ipi}{\operatorname{I}_{\pi}}
\newcommand{\Bpi}{\operatorname{B}_{\pi}}
\newcommand{\cdpi}{\operatorname{cd}_{\pi}}

\title[Two Isaacs $\pi$-partial character degrees]
{Groups with two distinct irreducible Isaacs
$\pi$-partial character degrees}

\author[Kaveh Dastouri]{Kaveh Dastouri\,\orcidlink{0000-0001-8075-5515}}
\address{Beijing International Center for Mathematical Research,
Peking University, Beijing, 100871, China}
\email{k.dastouri@bicmr.pku.edu.cn}

\author[Mohsen Ghasemi]{Mohsen Ghasemi\,\orcidlink{https://orcid.org/0000-0002-5861-8490}}
\address{Department of Mathematics, Urmia University, Urmia 57135, Iran}
\email{m.ghasemi@urmia.ac.ir}


\begin{document}

\begin{abstract}
Let $G$ be a $\pi$-separable group with
$\operatorname{cd}_{\pi}(G)=\{1,m\}$, where $m>1$. We prove that every irreducible Isaacs $\pi$-partial character of $G$ is monomial and hence that $G$ is $\pi$-solvable. We then construct an explicit normal series with at most two $\pi$-factors, establishing that $l_{\pi}(G)\leq 2$.
\end{abstract}

\maketitle

\section{Introduction}
For a finite group $G$, write
$\operatorname{cd}(G)=\{\chi(1):\chi\in\Irr(G)\}$.
The set $\operatorname{cd}(G)$ contains substantial information about the structure of $G$, and its properties have been studied extensively for several decades.
In particular, Isaacs and Passman proved that a group with exactly one
nonlinear irreducible character degree is metabelian
\cite[Corollary~12.6]{IsaacsCT}; see also
\cite[Theorem~27.1]{Huppert}.  For a more precise description of the structure of groups $G$ satisfying
$\operatorname{cd}(G)=\{1,m\}$, see
\cite[Theorem~12.5]{IsaacsCT}.

There is a related result for modular characters.  If $p$ is an odd prime,
Navarro, Tiep and Tong-Viet proved that a finite group with exactly two
irreducible $p$-Brauer character degrees is solvable
(See \cite[Theorem~B]{NTV}).  The qualification that $p$ be odd is essential, since the same paper
describes nonsolvable groups with exactly two irreducible
$2$-Brauer character degrees (See \cite[Theorem~C]{NTV}).

Let $\pi$ be a set of primes and let $G$ be $\pi$-separable.  We denote by
$\Ipi(G)$ the set of irreducible Isaacs $\pi$-partial characters and put
\[
  \cdpi(G)=\{\varphi(1):\varphi\in\Ipi(G)\}.
\]
When $\pi=\pi(G)$, the set of all prime divisors of $|G|$, every finite group $G$ is $\pi$-separable and
$\operatorname{I}_{\pi}(G)=\operatorname{Irr}(G)$,
$\operatorname{cd}_{\pi}(G)=\operatorname{cd}(G)$.
On the other hand, when $\pi=p'$ and $G$ is $p$-solvable, we have
$\operatorname{I}_{p'}(G)=\operatorname{IBr}_{p}(G)$,
so $\operatorname{cd}_{p'}(G)$ is precisely the set of irreducible $p$-Brauer character degrees of $G$.  We study the next case after the linear one,
namely
\[
  \cdpi(G)=\{1,m\}, \qquad m>1.
\]
Our first main result is the following.

\begin{theorem}\label{thm:main-monomial}
Let $G$ be a $\pi$-separable group with $\cdpi(G)=\{1,m\}$.  Then every
member of $\Ipi(G)$ is monomial.  In particular, $G$ is an
$M_{\pi}$-group.
\end{theorem}

For a positive integer $n$, denote its $\pi$-part and $\pi'$-part by $n_{\pi}$ and $n_{\pi'}$, respectively. When both $m_{\pi}$ and $m_{\pi'}$ are greater than $1$, the two-degree hypothesis yields the following additional structural information.

\begin{proposition}\label{prop:structure-intro}
Assume the hypotheses of Theorem~\ref{thm:main-monomial}, and suppose that
$m_{\pi}>1$ and $m_{\pi'}>1$.  Set
$\sigma=\{p\in\pi:p\mid m\}$.
Then $G$ has a normal Hall $\sigma'$-subgroup $K$ such that $G/K$ is
abelian.  If $\varphi\in\Ipi(G)$ has degree $m$ and
$\theta\in\Ipi(K)$ lies under $\varphi$, then
$\theta(1)=m_{\pi'}$.
\end{proposition}

Our second main result concerns $\pi$-length.  As usual, $l_{\pi}(G)$ is
the least number of $\pi$-factors in a normal series whose factors are
$\pi$-groups or $\pi'$-groups.

\begin{theorem}\label{thm:length-two}
Let $G$ be a $\pi$-separable group with $\cdpi(G)=\{1,m\}$.  Then
$l_{\pi}(G)\leq 2$.
The group $G$ is $\pi$-solvable, and the length bound is best possible.
\end{theorem}

The proof of Theorem~\ref{thm:length-two} is independent of general
derived-length bounds for $M_{\pi}$-groups.  It constructs an explicit
$\pi$-series from the cores of subgroups inducing the nonlinear partial
characters.

\section{Preliminaries}

Write $G^{0}$ for the set of $\pi$-elements of a $\pi$-separable group
$G$.  An Isaacs $\pi$-partial character is the restriction to $G^{0}$ of
an ordinary character.  Isaacs constructed a canonical set
$\Bpi(G)\subseteq\Irr(G)$ such that restriction to $G^{0}$ gives a
degree-preserving bijection
\[
  \Bpi(G)\longrightarrow\Ipi(G).
\]
We refer to \cite[Chapters~4 and~5]{IsaacsSolvable} for the basic theory.

A member $\varphi\in\Ipi(G)$ is \emph{monomial} if
$\varphi=\lambda^{G}$ for a linear member $\lambda\in\Ipi(H)$ of some
subgroup $H\leq G$.  The group $G$ is an $M_{\pi}$-group if every member
of $\Ipi(G)$ is monomial.

We next record two elementary monomiality lemmas.

\begin{lemma}\label{lem:pi-prime-degree}
Let $G$ be $\pi$-separable and let $\varphi\in\Ipi(G)$.  If
$\varphi(1)$ is a $\pi'$-number, then $\varphi$ is monomial.
\end{lemma}

\begin{proof}
By \cite[Corollary~5.5]{IsaacsSolvable}, there are a subgroup $H\leq G$
and a character $\theta\in\Ipi(H)$ such that $\theta(1)$ is a
$\pi$-number and $\theta^{G}=\varphi$.  Thus
\(
  \varphi(1)=|G:H|\theta(1).
\)
Since $\varphi(1)$ is a $\pi'$-number, we have $\theta(1)=1$.
\end{proof}

\begin{lemma}\label{lem:ordinary-two-degrees}
If a finite group $G$ satisfies $\operatorname{cd}(G)=\{1,n\}$, then
$G$ is an $M$-group.
\end{lemma}
\begin{proof}
The assertion follows from the proof of \cite[Theorem~27.1]{Huppert}, where it is shown that every finite group with exactly one nonlinear irreducible character degree is a monomial group.
\end{proof}

We use three standard facts about partial characters.  First, if all
members of $\Ipi(G)$ have $\pi$-number degree, then $G$ has a normal Hall
$\pi'$-subgroup (See \cite[Theorem~3.17]{IsaacsSolvable}).  Second, if
$p\in\pi$ divides the degree of every nonlinear member of $\Ipi(G)$, then
$G$ has a normal $p$-complement (See \cite[Theorem~1.2]{DI}).  Third, if
$N\unlhd G$ and $\varphi\in\Ipi(G)$, then
\begin{equation}\label{eq:partial-clifford}
  \varphi_N=e\sum_{i=1}^{t}\theta_i,
\end{equation}
where the $\theta_i$ are distinct members of $\Ipi(N)$ forming one
$G$-orbit, and $et$ divides $|G:N|$
(See \cite[Corollary~5.7]{IsaacsSolvable}).  In particular, the characters
$\theta_i$ in \eqref{eq:partial-clifford} belong to $\Ipi(N)$.

We shall also use the Clifford correspondence for partial characters
(See \cite[Theorem~5.11]{IsaacsSolvable}).  If $\theta\in\Ipi(N)$ and
$T=I_G(\theta)$, induction gives a bijection
\begin{equation}\label{eq:partial-correspondence}
  \Ipi(T\mid\theta)\longrightarrow\Ipi(G\mid\theta).
\end{equation}

The following convenient observations collects the extension argument
needed below.
\begin{lemma}\label{lem:canonical-lifts-equivariant}
Let $N\unlhd G$, where $G$ is $\pi$-separable.  Suppose that
$\theta\in\Ipi(N)$, and let $\gamma\in\Bpi(N)$ be the canonical lift
of $\theta$.  Then, for every $g\in G$, the character $\gamma^g$ is
the canonical lift of $\theta^g$.  In particular, if $\theta$ is
$G$-invariant, then $\gamma$ is $G$-invariant.
\end{lemma}

\begin{proof}
By \cite[Corollary~4.21(b)]{IsaacsSolvable}, some irreducible
constituent $\chi$ of $\gamma^G$ belongs to $\Bpi(G)$.  By Frobenius
reciprocity, $\gamma$ is an irreducible constituent of $\chi_N$.
Since $N\unlhd G$, Clifford theory shows that $\gamma^g$ is also an
irreducible constituent of $\chi_N$ for every $g\in G$.  It follows
from \cite[Corollary~4.21(a)]{IsaacsSolvable} that
$\gamma^g\in\Bpi(N)$.

Moreover,
\[
   (\gamma^g)^0=(\gamma^0)^g=\theta^g.
\]
Thus $\gamma^g$ is the canonical lift of $\theta^g$, by
\cite[Theorem~5.1]{IsaacsSolvable}.  In particular, if $\theta$ is
$G$-invariant, then $\theta^g=\theta$, and the uniqueness of the
canonical lift gives $\gamma^g=\gamma$ for every $g\in G$.
\end{proof}

\begin{lemma}\label{lem:coprime-extension}
Let $N\unlhd G$, where $G$ is $\pi$-separable, and suppose that
$G/N$ is abelian and $(|G:N|,|N|)=1$.
If $\theta\in\Ipi(N)$ is $G$-invariant, then every member of
$\Ipi(G\mid\theta)$ has degree $\theta(1)$.
\end{lemma}

\begin{proof}
Let $\gamma\in\Bpi(N)$ be the canonical lift of $\theta$.  By
Lemma~\ref{lem:canonical-lifts-equivariant}, $\gamma$ is
$G$-invariant.  Since $(|G:N|,|N|)=1$,
\cite[Corollary~8.16]{IsaacsCT} guarantees that $\gamma$ extends to
a character $\widehat{\gamma}\in\Irr(G)$.  Gallagher's theorem
\cite[Corollary~6.17]{IsaacsCT} gives
\[
   \Irr(G\mid\gamma)
      =\{\widehat{\gamma}\beta:\beta\in\Irr(G/N)\}.
\]
Since $G/N$ is abelian, every $\beta\in\Irr(G/N)$ is linear.
Therefore,
\[
   \xi(1)=\gamma(1)
   \qquad\text{for every }\xi\in\Irr(G\mid\gamma).
\]

Now let $\alpha\in\Ipi(G\mid\theta)$, and let
$\chi\in\Bpi(G)$ be its canonical lift.  Since $\chi^0=\alpha$, we have
\[
   e\theta=\alpha_N=(\chi^0)_N=(\chi_N)^0
      =f\sum_{i=1}^{t}\psi_i^0.
\]
The characters $\psi_i^0$ are distinct members of $\Ipi(N)$.
Consequently, uniqueness of decomposition into irreducible
$\pi$-partial characters gives
\[
   t=1,\qquad \psi_1^0=\theta,\qquad e=f.
\]
By the uniqueness of the canonical lift of $\theta$,
\cite[Theorem~5.1]{IsaacsSolvable}, we have $\psi_1=\gamma$.
Thus $\chi\in\Irr(G\mid\gamma)$.

By the Gallagher description above, $\chi_N=\gamma$.
It follows that $f=1$, and hence also $e=1$. In particular,
\[
   \alpha(1)=\chi(1)=\gamma(1)=\theta(1).
\]
\end{proof}

\section{Two partial character degrees}

We first prove the structural statement from the introduction.

\begin{proof}[Proof of Proposition~\ref{prop:structure-intro}]
For each $p\in\sigma$, the prime $p$ divides the degree of every nonlinear
member of $\Ipi(G)$.  Hence $G$ has a normal $p$-complement $K_p$ by
\cite[Theorem~1.2]{DI}.  Set
\[
  K=\bigcap_{p\in\sigma}K_p.
\]
Since $K=\bigcap_{p\in\sigma}K_p$, we have
\[
   |G:K|\mid\prod_{p\in\sigma}|G:K_p|.
\]
As each $|G:K_p|$ is a power of $p$, it follows that $|G:K|$ is a
$\sigma$-number.  On the other hand,
$K\leq K_p$ for every $p\in\sigma$, and hence no prime in $\sigma$
divides $|K|$.  Thus $K$ is a normal Hall $\sigma'$-subgroup of $G$.

Let $\varphi\in\Ipi(G)$ have degree $m$, and let
$\theta\in\Ipi(K)$ lie under $\varphi$.  By
\eqref{eq:partial-clifford},
\[
  m=et\,\theta(1), \qquad et\mid |G:K|.
\]
The degree of the canonical lift of $\theta$ divides $|K|$, and therefore
$\theta(1)$ is a $\sigma'$-number.  It follows that
\[
  \theta(1)=m_{\sigma'}=m_{\pi'}.
\]
Here the second equality holds because every prime divisor of $m$ that
belongs to $\pi$ lies in $\sigma$.

Since every irreducible constituent of $\varphi_K$ has degree
$m_{\pi'}>1$ whenever $\varphi(1)=m$, no nonlinear member of
$\Ipi(G)$ lies over $1_K$.  Hence $\Ipi(G\mid 1_K)=\Ipi(G/K)$ consists entirely of linear
characters.  Since $G/K$ is a $\pi$-group, we have
$\Ipi(G/K)=\Irr(G/K)$, and it follows that $G/K$ is abelian.
\end{proof}

\begin{proof}[Proof of Theorem~\ref{thm:main-monomial}]
We distinguish three cases.

Suppose first that $m$ is a $\pi'$-number.  Then every member of
$\Ipi(G)$ is monomial by Lemma~\ref{lem:pi-prime-degree}.

Suppose next that $m$ is a $\pi$-number.  All degrees in $\cdpi(G)$ are
$\pi$-numbers, so $G$ has a normal Hall $\pi'$-subgroup $H$ by
\cite[Theorem~3.17]{IsaacsSolvable}.  Necessarily
$H=\mathbf O_{\pi'}(G)$.  Since $H=\mathbf{O}_{\pi'}(G)$,
\cite[Corollary~4.22]{IsaacsSolvable} gives
$H\leq\ker(\chi)$ for every $\chi\in\Bpi(G)$.  It follows that
\[
   \Ipi(G)=\Ipi(G/H)=\Irr(G/H),
   \qquad
   \operatorname{cd}(G/H)=\{1,m\}.
\]
By Lemma~\ref{lem:ordinary-two-degrees}, $G/H$ is an $M$-group.
Consequently, every member of
\[
   \Irr(G/H)=\Ipi(G/H)=\Ipi(G)
\]
is monomial.  Therefore $G$ is an $M_\pi$-group.

It remains to consider the mixed case $m_{\pi}>1$ and $m_{\pi'}>1$.
Let $K$ and $\sigma$ be as in Proposition~\ref{prop:structure-intro}, and
fix $\varphi\in\Ipi(G)$ of degree $m$.  Choose
$\theta\in\Ipi(K)$ below $\varphi$, and put $T=I_G(\theta)$.  By the
proposition \ref{prop:structure-intro},
\[
  \theta(1)=m_{\pi'}.
\]
Since characters of $K$ are invariant under inner automorphisms,
$K\leq T$; hence $T/K$ is an abelian $\sigma$-group.  Since $K\unlhd T$ is a Hall $\sigma'$-subgroup, $T/K$ is abelian,
and $\theta$ is $T$-invariant, Lemma~\ref{lem:coprime-extension}
applies. Hence every member of $\Ipi(T\mid\theta)$ has degree
$\theta(1)=m_{\pi'}$, which is a $\pi'$-number, and is therefore
monomial by Lemma~\ref{lem:pi-prime-degree}.

By the partial-character Clifford correspondence
\eqref{eq:partial-correspondence}, there is an
$\alpha\in\Ipi(T\mid\theta)$ such that $\alpha^G=\varphi$ and by transitivity of induction, $\varphi$ is monomial.  The linear members of
$\Ipi(G)$ are monomial as well.  Thus $G$ is an $M_{\pi}$-group in every
case.
\end{proof}

\section{\texorpdfstring{$\pi$}{pi}-length}

\begin{proof}[Proof of Theorem~\ref{thm:length-two}]
Put $N=\mathbf O_{\pi'}(G)$ and $\overline G=G/N$. Again since $N$ is contained in the kernel
of every member of $\Ipi(G)$,
   $\Ipi(\overline G)=\Ipi(G)$,
and this identification preserves character degrees.
It is therefore enough to prove the bound for $\overline G$, since a
$\pi$-series of $\overline G$ lifts to $G$ and adjoining
$1\unlhd N$ adds only a $\pi'$-factor.  Moreover,
$\mathbf O_{\pi'}(\overline G)=1$ and therefore,  replacing $G$ by
$\overline G$, we may therefore assume that
\begin{equation}\label{eq:trivial-pi-prime-core}
  \mathbf O_{\pi'}(G)=1.
\end{equation}

By Theorem~\ref{thm:main-monomial}, every nonlinear
$\varphi\in\Ipi(G)$ can be written
\[
  \varphi=\lambda_{\varphi}^{G},
\]
where $\lambda_{\varphi}$ is a linear $\pi$-partial character of a
subgroup $H_{\varphi}\leq G$.  In particular,
$|G:H_{\varphi}|=m$.  Set
\[
  C=G'\cap
    \bigcap_{\substack{\varphi\in\Ipi(G)\\ \varphi(1)=m}}
       \operatorname{core}_{G}(H_{\varphi}).
\]
This is a normal subgroup of $G$.

We first claim that every $\pi$-element of $G'$ belongs to $C$.  Fix a
nonlinear $\varphi$ and write $H=H_{\varphi}$.  The restriction to the
$\pi$-elements of the permutation character $(1_H)^G$ is a
$\pi$-partial character of degree $m$ containing the principal partial
character.  In view of $\cdpi(G)=\{1,m\}$, all its irreducible constituents must
be linear, since a constituent of degree $m$, together with the
principal constituent, would make its degree greater than $m$. If $x\in G'$
is a $\pi$-element, every linear partial character has value $1$ at
$x$.  Consequently
\[
  (1_H)^G(x)=(1_H)^G(1)=m.
\]
A permutation character takes its degree as its value precisely when
the element fixes every coset.  Hence
$x\in\operatorname{core}_{G}(H)$.  As $\varphi$ was arbitrary, the
claim follows. Also, it follows from the claim that $G'/C$ is a $\pi'$-group.

We next prove that $C$ is abelian.  Let $x$ be a $\pi$-element of $C'$.
Every linear member of $\Ipi(G)$ has value $1$ at $x$, since
$C'\leq G'$.  If $\varphi=\lambda_{\varphi}^{G}$ is nonlinear, then
$C'\leq\operatorname{core}_{G}(H_{\varphi})$ and
$C'\leq H_{\varphi}'$.  Thus every conjugate of $x$ belongs to
$H_{\varphi}'$.  The canonical lift of the linear partial character
$\lambda_{\varphi}$ is an ordinary linear character of
$H_{\varphi}$, so $\lambda_{\varphi}$ has value $1$ on these
conjugates.  The induction formula gives
\[
  \varphi(x)=|G:H_{\varphi}|=m=\varphi(1).
\]
If $\widehat\varphi\in\Bpi(G)$ is the canonical lift of $\varphi$, then
$\widehat\varphi(x)=\varphi(x)=\varphi(1)=\widehat\varphi(1)$, and
hence $x\in\ker(\widehat\varphi)$.  The same conclusion holds for the
canonical lifts of the linear partial characters.  Thus $x$ belongs
to the kernel of every member of $\Bpi(G)$.  By
\cite[Corollary~4.22]{IsaacsSolvable} and
\eqref{eq:trivial-pi-prime-core}, we have $x=1$.  Hence $C'$ has no
nonidentity $\pi$-elements, and Cauchy's theorem shows that $C'$ is a
$\pi'$-group.  As $C'$ is
normal in $G$, \eqref{eq:trivial-pi-prime-core} yields $C'=1$.

Now $C$ is abelian.  Its Hall $\pi'$-subgroup is characteristic in $C$
and hence normal in $G$; it is therefore trivial by
\eqref{eq:trivial-pi-prime-core}.  Thus $C$ is a $\pi$-group.

Finally, let $A/G'$ be the unique Hall $\pi'$-subgroup of the abelian
group $G/G'$.  Then $A\unlhd G$, the factor $G/A$ is a $\pi$-group,
indeed an abelian $\pi$-group, and $A/C$ is a $\pi'$-group because both
$G'/C$ and $A/G'$ are
$\pi'$-groups.  We have constructed the normal series
\[
  1\unlhd C\unlhd A\unlhd G
\]
with factors of types $\pi,\pi',\pi$, respectively.  Hence
$l_{\pi}(G)\leq2$.  Both $\pi$-factors are abelian, so $G$ is
$\pi$-solvable as well.

The bound is sharp. Let $G=S_4$ and $\pi=\{2\}$. Since $S_4$ is
solvable and $\{2\}=3'\cap\pi(G)$, we have
    $\Ipi(S_4)=\IBrthree(S_4)$ and $\cdpi(G)=\{1,3\}$.
The normal series
\[
   1\unlhd V_4\unlhd A_4\unlhd S_4
\]
has factors of types $\pi$, $\pi'$, and $\pi$, respectively, and hence
$l_\pi(G)\leq 2$. On the other hand,
$\mathbf O_{2'}(S_4)=1$ and $S_4$ has no normal Sylow $2$-subgroup.
Thus $l_\pi(G)>1$, and consequently
  $ l_\pi(S_4)=2$.
Therefore, the bound in Theorem~\ref{thm:length-two} is sharp.
\end{proof}

\section{Further questions}

A persistent theme in character theory is that a small set of character
degrees should force strong restrictions on the structure of the group.  In
the ordinary setting, Isaacs proved that
$|\operatorname{cd}(G)|=3$ implies $G^{(3)}=1$
(See \cite[Theorem~12.15]{IsaacsCT}).  In the discussion following that theorem,
Isaacs also records the broader problem of bounding the derived length of a
solvable group in terms of the number of its irreducible character degrees.
Isaacs $\pi$-theory provides a natural setting in which to ask analogous
questions: it specializes to ordinary character theory when
$\pi=\pi(G)$ and to Brauer character theory for $p$-solvable groups when
$\pi=p'$.

Theorem~\ref{thm:main-monomial} settles the case of two distinct degrees.
If instead $\cdpi(G)=\{1\}$, then
\cite[Theorem~3.17]{IsaacsSolvable} gives a normal Hall
$\pi'$-subgroup $N$ of $G$.  Inflation is a degree-preserving bijection
from $\Irr(G/N)$ onto $\Ipi(G)$, so $G/N$ is abelian.
Thus a $\pi$-separable group with at most two distinct irreducible
$\pi$-partial character degrees is $\pi$-solvable.  This suggests the next
case.

\begin{question}\label{ques:three-degrees}
Let $G$ be a $\pi$-separable group.  If
\[
  |\cdpi(G)|=3,
\]
must $G$ be $\pi$-solvable?
\end{question}

When $\pi=\pi(G)$, Question~\ref{ques:three-degrees} has an affirmative
answer by Isaacs' theorem cited above.  Moreover, the number three cannot
be replaced by four: for $G=A_5$ and $\pi=\pi(G)=\{2,3,5\}$, one has
\[
  \cdpi(G)=\operatorname{cd}(A_5)=\{1,3,4,5\},
\]
whereas $A_5$ is not $\pi$-solvable.  Thus an affirmative answer to
Question~\ref{ques:three-degrees} would be best possible.

There is also a natural length version of the same philosophy.  Suppose
first that $|\cdpi(G)|=1$.  Then $\cdpi(G)=\{1\}$, and
\cite[Theorem~3.17]{IsaacsSolvable} yields a normal Hall
$\pi'$-subgroup of $G$; hence $l_{\pi}(G)\leq1$.  Theorem
\ref{thm:length-two} establishes the corresponding bound when the degree
set has size two.  These cases lead to the following question.

\begin{question}\label{ques:length-degrees}
Let $G$ be a $\pi$-separable group.  Is it always true that
\[
  l_{\pi}(G)\leq |\cdpi(G)|\,?
\]
\end{question}

\par\smallskip
Question~\ref{ques:length-degrees} has an affirmative answer when
$\pi=\{p\}$ consists of a single prime. Indeed, in this case
$\pi$-separability is equivalent to $p$-solvability, and
\cite[Theorem~3.1]{Grittini}, together with the degree-preserving
canonical-lift correspondence, yields
$l_{\{p\}}(G)\leq \bigl|\operatorname{cd}_{\{p\}}(G)\bigr|$.

\section*{Acknowledgments}

The first author is grateful to Gabriel Navarro for providing
counterexamples that ruled out an earlier approach.

\end{document}